\documentclass[11pt]{article}

\usepackage[T1]{fontenc}
\usepackage[utf8]{inputenc}
\usepackage{lmodern}
\usepackage{microtype}
\usepackage{indentfirst}
\usepackage[a4paper,margin=1in]{geometry}
\usepackage{amsmath,amssymb,amsthm,mathtools}
\usepackage{booktabs}
\usepackage{xcolor}
\usepackage{hyperref}
\usepackage[nameinlink,capitalise,noabbrev]{cleveref}

\hypersetup{colorlinks=true,linkcolor=blue,citecolor=blue,urlcolor=blue,
  pdfauthor={Zhekai Pang}}
\DeclareRobustCommand{\eqref}[1]{%
  \textup{\hyperref[#1]{\textcolor{red}{(\ref*{#1})}}}%
}
\makeatletter
\renewcommand{\tagform@}[1]{%
  \maketag@@@{\color{red}(\ignorespaces#1\unskip\@@italiccorr)}%
}
\makeatother

\newtheorem{theorem}{Theorem}[section]
\newtheorem{lemma}[theorem]{Lemma}
\newtheorem{proposition}[theorem]{Proposition}

\theoremstyle{definition}

\theoremstyle{remark}

\newcommand{\R}{\mathbb{R}}
\newcommand{\dd}{\,\mathrm{d}}

\title{Sharp dimension growth of the maximal number of modes of Gaussian mixtures}
\hypersetup{pdftitle={Sharp dimension growth of the maximal number of modes of Gaussian mixtures}}
\author{Zhekai Pang\\
\small Universitat Pompeu Fabra, Barcelona, Spain\\
\small\texttt{zhekai.pang@upf.edu}}
\date{}
\begin{document}
\maketitle
\begin{abstract}
We prove that, for every fixed $k\ge2$, the maximal number of modes
of a $k$-component Gaussian mixture on $\R^d$ is of order $d^{k-1}$.
The lower bound follows from a construction with diagonal covariance
matrices and at least $\binom{d+k-1}{d}$ nondegenerate modes.
For the upper bound, ratios of weighted component densities reduce the
critical point equations to a system in $k-1$ variables. We bound the
number of its nondegenerate roots by the Khovanskii--Rolle method.
\end{abstract}



\section{Introduction}\label{sec:introduction}

Let $d,k\ge1$ be integers. For $1\le i\le k$, let $\mu_i\in\R^d$
and let $\Sigma_i$ be a symmetric positive definite $d\times d$ matrix.
The Gaussian density with mean $\mu_i$ and covariance matrix $\Sigma_i$ is
\[
 f_i(x)=\frac{1}{(2\pi)^{d/2}\sqrt{\det\Sigma_i}}
 \exp\Big(-\frac{1}{2}(x-\mu_i)^\top\Sigma_i^{-1}(x-\mu_i)\Big),
 \qquad x\in\R^d.
\]
A $k$-component Gaussian mixture has density
\[
 f(x)=\sum\limits_{i=1}^k w_i f_i(x),\qquad
 w_i>0,\quad\sum\limits_{i=1}^k w_i=1.
\]
A mode is a local maximum of $f$. It is nondegenerate if
$\nabla^2f$ is negative definite there. Let $m(d,k)$ be the supremum of
the number of modes over these mixtures.

The exact values
\[
 m(1,k)=k,\qquad m(d,1)=1,\qquad m(d,2)=d+1
\]
are known \cite{CPW2003,RR2012}. Am\'endola and Rodriguez \cite{AR2026}
proved that each mixture has finitely many critical points and asked for
bounds on $m(d,k)$ sharp in $d$ and $k$. Okuno \cite{Okuno2026} also
proved finiteness.

The expression $\binom{d+k-1}{d}$ appeared in Sturmfels's equality
conjecture discussed at the 2011 AIM workshop and recorded by Am\'endola,
Engstr\"om, and Haase \cite{AEH2020}. They proved
$m(d,k)\ge\binom{k}{d}+k$ for $d,k\ge2$, which gives the binomial
lower bound when $d=2$. Kabata, Matsumoto, and Okuno \cite{KMO2026}
constructed a mixture with $m(2,3)\ge7>\binom{4}{2}=6$, so the
proposed equality fails.

For fixed $k\ge3$, Nguyen's explicit padding and product family
\cite[Theorem~4.4 and Corollary~4.5]{Nguyen2026} gives a lower bound
of order $d^{\lfloor\log_2k\rfloor}$, while his augmented upper bound
\cite[Theorem~3.12]{Nguyen2026} is $O_k(d^k)$. The lower exponent
comes from products of at most $\lfloor\log_2k\rfloor$ two-component
constructions on balanced coordinate blocks.

\begin{samepage}
We prove the following result.

\begin{theorem}\label{thm:main}
For every fixed integer $k\ge2$, as $d\to\infty$ we have
\begin{equation}\label{eq:main-fixed-k}
 m(d,k)=\Theta_k(d^{k-1}).
\end{equation}
\end{theorem}
\end{samepage}

For the upper bound, we reduce the critical point equations to a
system in $k-1$ variables \cite[Theorem~3.8]{Nguyen2026}.
The derivatives of the reduced equations become polynomials of degree $O_k(d)$ after
clearing positive denominators. The Khovanskii--Rolle reduction
\cite[Theorem~2.3]{IY1995} then gives polynomial systems with $k-1$
equations of degree $O_k(d)$. B\'ezout's bound completes the count.
We obtain the lower bound from the following construction.

\begin{samepage}
\begin{theorem}\label{thm:construction}
For all $d,k\ge1$, there is a $k$-component Gaussian mixture on $\R^d$
with diagonal covariance matrices and at least $\binom{d+k-1}{d}$
nondegenerate modes. Consequently,
\begin{equation}\label{eq:main-lower}
 m(d,k)\ge\binom{d+k-1}{d}.
\end{equation}
\end{theorem}

\end{samepage}

\begin{samepage}
The construction also gives $\Sigma_1\succ\Sigma_2\succ\cdots\succ\Sigma_k$
when $k\ge2$. Thus the exponent $k-1$ is unchanged even for diagonal
covariance matrices with this strict ordering.
\end{samepage}

Section~\ref{sec:nested} constructs mixtures for the lower bound and proves Theorem~\ref{thm:construction}.
Section~\ref{sec:upper} proves the upper bound and Theorem~\ref{thm:main}.

\section{Lower bound construction}
\label{sec:nested}

\begin{samepage}
\subsection{Adding one coordinate}

A Gaussian term means a positive multiple of a Gaussian density with
positive definite covariance. In dimension zero, we use positive constants
and count one nondegenerate mode.

\begin{lemma}\label{lem:nested-lift}
Let $g_1,\ldots,g_k$ be Gaussian terms on $\R^s$. For $1\le j\le k$,
let $N_j$ be a nonnegative integer such that $\sum\limits_{i=1}^j g_i$
has at least $N_j$ nondegenerate modes. There are Gaussian terms
$G_1,\ldots,G_k$ on $\R^{s+1}$ such that, for every $1\le l\le k$,
the sum $\sum\limits_{i=1}^l G_i$ has at least
$\sum\limits_{j=1}^l N_j$ nondegenerate modes.
\end{lemma}
\end{samepage}

\begin{proof}
For each $1\le j\le k$, choose $N_j$ distinct nondegenerate modes
of $\sum\limits_{i=1}^j g_i$. Keep the terms $g_i$ and all these
mode choices fixed. We first study the construction as
$\varepsilon\to0$ and choose a specific value of $\varepsilon$ at the end.
For $0<\varepsilon\le1/2$ and each $1\le i\le k$, let
\[
 G_i(y,z)=\exp\Big(-\frac{1}{2}\varepsilon^{-6i}
                   (y-\varepsilon^{3i+1})^2\Big)g_i(z).
\]
Fix $1\le j\le l\le k$. We will show that each selected mode
of $\sum\limits_{i=1}^j g_i$ gives a nondegenerate mode of
$\sum\limits_{i=1}^l G_i$ near $y=\varepsilon^{3j+1}$.

\medskip
\noindent\emph{The Gaussian factors near $y=\varepsilon^{3j+1}$.}
Let $y=\varepsilon^{3j+1}(1+u)$, where $|u|\le1/3$.
Then
\[
 G_i(y,z)=\exp\Big(-\frac{1}{2}\varepsilon^2
             \big[\varepsilon^{3(j-i)}(1+u)-1\big]^2\Big)g_i(z).
\]
We let
\[
 H_i(u)=\exp\Big(-\frac{1}{2}\varepsilon^2
             \big[\varepsilon^{3(j-i)}(1+u)-1\big]^2\Big).
\]
Differentiating with respect to $u$, with $\varepsilon$ fixed, gives
\begin{equation}\label{eq:lift-factor-derivatives}
 \begin{aligned}
 H_i'&=-\varepsilon^{3(j-i)+2}
       \big[\varepsilon^{3(j-i)}(1+u)-1\big]H_i,\\
 H_i''&=\varepsilon^{6(j-i)+2}
       \Big(\varepsilon^2\big[\varepsilon^{3(j-i)}(1+u)-1\big]^2-1\Big)H_i.
 \end{aligned}
\end{equation}
The estimates below are uniform for $|u|\le1/3$ as $\varepsilon\to0$.
For $i<j$, the bound $\varepsilon^{3(j-i)}\le\varepsilon^3$ gives
\[
 \varepsilon^2\big[\varepsilon^{3(j-i)}(1+u)-1\big]^2
 =\varepsilon^2+O(\varepsilon^5).
\]
Taylor's formula and \eqref{eq:lift-factor-derivatives} therefore give
\[
 H_i=1-\frac{1}{2}\varepsilon^2+O(\varepsilon^4),\qquad
 H_i'=O(\varepsilon^5),\qquad H_i''=O(\varepsilon^8).
\]
For $i=j$, the factor is $\exp(-\frac{1}{2}\varepsilon^2u^2)$, so
\[
 H_i=1-\frac{1}{2}\varepsilon^2u^2+O(\varepsilon^4),\qquad
 H_i'=-\varepsilon^2u+O(\varepsilon^4),\qquad
 H_i''=-\varepsilon^2+O(\varepsilon^4).
\]
For $i>j$, since $|u|\le1/3$, we have
$1+u-\varepsilon^{3(i-j)}>1/2$. Hence
\[
 H_i(u)=\exp\Big(-\frac{1}{2}\varepsilon^{6(j-i)+2}
                  \big[1+u-\varepsilon^{3(i-j)}\big]^2\Big)
 \le\exp\Big(-\frac{1}{8}\varepsilon^{6(j-i)+2}\Big).
\]
Also, $|1+u-\varepsilon^{3(i-j)}|\le2$, so
\eqref{eq:lift-factor-derivatives} gives
\[
 |H_i'|\le2\varepsilon^{6(j-i)+2}H_i,\qquad
 |H_i''|\le\Big(4\varepsilon^{12(j-i)+4}
                    +\varepsilon^{6(j-i)+2}\Big)H_i.
\]
Using the fourth-order term of the exponential series, we obtain
\[
 |H_i|+|H_i'|+|H_i''|
 \le C\varepsilon^{12(j-i)+4}
       \exp\Big(-\frac{1}{8}\varepsilon^{6(j-i)+2}\Big)
 \le C\varepsilon^{12(i-j)-4}\le C\varepsilon^8.
\]

We now sum the factors. Let
\[
 F_\varepsilon(u,z)=\sum\limits_{i=1}^l H_i(u)g_i(z).
\]
The terms with $i<j$, $i=j$ and $i>j$ give, respectively,
\begin{align}
 F_\varepsilon(u,z)
 &=\Big(1-\frac{1}{2}\varepsilon^2\Big)\sum\limits_{i=1}^{j-1}g_i(z)
   +\Big(1-\frac{1}{2}\varepsilon^2u^2\Big)g_j(z)
   +O(\varepsilon^4)\notag\\
 &=\Big(1-\frac{1}{2}\varepsilon^2\Big)\sum\limits_{i=1}^j g_i(z)
   +\frac{1}{2}\varepsilon^2(1-u^2)g_j(z)+O(\varepsilon^4).
 \label{eq:lift-local-sum}
\end{align}

\begin{samepage}
On each fixed compact set of $z$, the functions $g_i$ and their
derivatives through order two are bounded. The estimates for
$H_i,H_i',H_i''$ therefore show that
\[
 F_\varepsilon(u,z)
 -\Big(1-\frac{1}{2}\varepsilon^2\Big)\sum\limits_{i=1}^j g_i(z)
 -\frac{1}{2}\varepsilon^2(1-u^2)g_j(z)
\]
and all its first and second partial derivatives in $(u,z)$ are
$O(\varepsilon^4)$, uniformly for $|u|\le1/3$ and $z$ in that compact set.
\par
\end{samepage}

\medskip
\noindent\emph{A new mode near each selected old mode.}
Let $z_*$ be one of the selected modes of $\sum\limits_{i=1}^j g_i$.
Choose $r,\lambda>0$ so that $g_j(z)\ge\lambda$ and
$\sum\limits_{i=1}^j\nabla^2g_i(z)\preceq-\lambda I_s$
for all $z$ with $\|z-z_*\|\le r$.
Since $\sum\limits_{i=1}^j\nabla g_i(z_*)=0$, integration along
the segment from $z_*$ to $z$ gives
\[
 (z-z_*)^\top\sum\limits_{i=1}^j\nabla g_i(z)
 =\int_0^1(z-z_*)^\top
      \Big[\sum\limits_{i=1}^j\nabla^2g_i(z_*+t(z-z_*))\Big]
      (z-z_*)\dd t
 \le-\lambda\|z-z_*\|^2.
\]
Differentiating \eqref{eq:lift-local-sum} gives, uniformly for
$|u|\le1/3$ and $\|z-z_*\|\le r$,
\begin{equation}\label{eq:lift-scaled-gradient}
 \partial_uF_\varepsilon=-\varepsilon^2u g_j(z)+O(\varepsilon^4),
 \qquad\nabla_zF_\varepsilon=\sum\limits_{i=1}^j\nabla g_i(z)+O(\varepsilon^2).
\end{equation}
For sufficiently small $\varepsilon$, \eqref{eq:lift-scaled-gradient} gives
$\partial_uF_\varepsilon(-1/3,z)>0$ and
$\partial_uF_\varepsilon(1/3,z)<0$ for all $z$ with $\|z-z_*\|\le r$.
Also, $(z-z_*)^\top\nabla_zF_\varepsilon(u,z)
\le-\lambda r^2+O(\varepsilon^2)<0$ for all $u,z$ with
$|u|\le1/3$ and $\|z-z_*\|=r$.
Thus a small move into the cylinder increases $F_\varepsilon$
at every boundary point. The maximum of $F_\varepsilon$ on the compact cylinder
$[-1/3,1/3]\times\{z:\|z-z_*\|\le r\}$ is attained at an interior point
$(u_\varepsilon,z_\varepsilon)$, where
$\partial_uF_\varepsilon(u_\varepsilon,z_\varepsilon)=0$ and
$\nabla_zF_\varepsilon(u_\varepsilon,z_\varepsilon)=0$.

Twice differentiating \eqref{eq:lift-local-sum} gives
\[
 \partial_u^2F_\varepsilon=-\varepsilon^2g_j(z)+O(\varepsilon^4),\quad
 \partial_u\nabla_zF_\varepsilon=-\varepsilon^2u\nabla g_j(z)+O(\varepsilon^4),\quad
 \nabla_z^2F_\varepsilon=\sum\limits_{i=1}^j\nabla^2g_i(z)+O(\varepsilon^2).
\]
Factoring $\varepsilon$ from the first row and first column of the
Hessian gives diagonal errors $O(\varepsilon^2)$ and the mixed block
$-\varepsilon u\nabla g_j(z)+O(\varepsilon^3)$.
Since $\nabla g_j$ is bounded for $\|z-z_*\|\le r$,
\[
 \left\|
 \begin{pmatrix}
 O(\varepsilon^2)&-\varepsilon u(\nabla g_j(z))^\top+O(\varepsilon^3)\\
 -\varepsilon u\nabla g_j(z)+O(\varepsilon^3)&O(\varepsilon^2)
 \end{pmatrix}
 \right\|_{\mathrm{op}}=O(\varepsilon),
\]
uniformly for all $u,z$ with $|u|\le1/3$ and $\|z-z_*\|\le r$.
Using $g_j(z)\ge\lambda$ and
$\sum\limits_{i=1}^j\nabla^2g_i(z)\preceq-\lambda I_s$ for all $z$
with $\|z-z_*\|\le r$, we obtain, for sufficiently small $\varepsilon$,
\[
 \nabla_{(u,z)}^2F_\varepsilon
 =\begin{pmatrix}\varepsilon&0\\0&I_s\end{pmatrix}
  \left[
   \begin{pmatrix}-g_j(z)&0\\0&\sum\limits_{i=1}^j\nabla^2g_i(z)\end{pmatrix}
   +O(\varepsilon)
  \right]
  \begin{pmatrix}\varepsilon&0\\0&I_s\end{pmatrix}
 \preceq-\frac{1}{2}\lambda
  \begin{pmatrix}\varepsilon^2&0\\0&I_s\end{pmatrix}\prec0.
\]
The affine change $y=\varepsilon^{3j+1}(1+u)$ also preserves
negative definiteness. Hence
$(\varepsilon^{3j+1}(1+u_\varepsilon),z_\varepsilon)$ is a
nondegenerate mode of $\sum\limits_{i=1}^l G_i$.
For $s=0$, omit the $z$ coordinate and the radial derivative
condition, and use only the first Hessian entry.

\medskip
\noindent\emph{Distinct modes and the choice of $\varepsilon$.}
For fixed $l$ and $j\le l$, choose the balls around the selected
old modes disjoint. The new modes then have distinct $z$-coordinates.
Their added coordinates lie in
\[
 y=\varepsilon^{3j+1}(1+u_\varepsilon)
 \in\Big[\frac{2}{3}\varepsilon^{3j+1},\frac{4}{3}\varepsilon^{3j+1}\Big].
\]
The intervals for different $j$ are disjoint, since
\[
 \frac{4}{3}\varepsilon^{3(j+1)+1}
 =\frac{4}{3}\varepsilon^3\varepsilon^{3j+1}
 <\frac{2}{3}\varepsilon^{3j+1}.
\]
There are finitely many choices of $l,j,z_*$. Choose a specific
$\varepsilon>0$ small enough that all these conclusions hold
simultaneously, and use this value in every $G_i$.
Summing over $1\le j\le l$ gives
$\sum\limits_{j=1}^l N_j$ distinct nondegenerate modes.
\end{proof}

\pagebreak
\subsection{Induction on the dimension}

\begin{proof}[Proof of Theorem~\ref{thm:construction}]
Fix $k\ge1$.

\medskip
\noindent\emph{Base case $d=1$.}
Apply Lemma~\ref{lem:nested-lift} with $s=0$, $g_i=1$ for
$1\le i\le k$, and $N_j=1$ for $1\le j\le k$.

\medskip
\noindent\emph{Induction step $d\to d+1$.}
Let $d\ge1$. Assume that Gaussian terms $g_1,\ldots,g_k$ on $\R^d$
have been constructed so that, for every $1\le j\le k$,
$\sum\limits_{i=1}^j g_i$ has at least $\binom{d+j-1}{d}$
nondegenerate modes. Apply Lemma~\ref{lem:nested-lift} with
$N_j=\binom{d+j-1}{d}$ for $1\le j\le k$.
For every $1\le l\le k$, the new sum $\sum\limits_{i=1}^l G_i$
on $\R^{d+1}$ has at least
\[
 \sum\limits_{j=1}^l N_j
 =\sum\limits_{j=1}^l\binom{d+j-1}{d}
 =\sum\limits_{j=1}^l\Bigg[\binom{d+j}{d+1}-\binom{d+j-1}{d+1}\Bigg]
 =\binom{d+l}{d+1}
\]
nondegenerate modes. Thus the required lower bound holds for every
$1\le l\le k$ in dimension $d+1$.

\medskip
\noindent\emph{Construction of the mixture.}
We now normalize the terms $G_1,\ldots,G_k$ obtained after $d$
applications of Lemma~\ref{lem:nested-lift}.
For $1\le r\le d$, let $x_r$ be the coordinate added at step $r$.
At each step $r$, we choose a new $\varepsilon_r\in(0,1/2]$ and use
the same $\varepsilon_r$ for all $k$ partial sums.
The formula for $G_i(y,z)$ in Lemma~\ref{lem:nested-lift} multiplies
the $i$th term at step $r$ by
\[
 \exp\Big(-\frac{1}{2}\varepsilon_r^{-6i}
                  (x_r-\varepsilon_r^{3i+1})^2\Big).
\]
Since the initial terms are $g_i=1$, after $d$ steps we obtain
for every $1\le i\le k$ and $x=(x_1,\ldots,x_d)^\top\in\R^d$,
\[
 G_i(x)=\prod\limits_{r=1}^d\exp\Big(-\frac{1}{2}\varepsilon_r^{-6i}
                       (x_r-\varepsilon_r^{3i+1})^2\Big)
 =\exp\Big(-\frac{1}{2}\sum\limits_{r=1}^d
       \varepsilon_r^{-6i}(x_r-\varepsilon_r^{3i+1})^2\Big).
\]
The Gaussian terms $G_i$ have covariance matrices
$\Sigma_i=\operatorname{diag}(\varepsilon_1^{6i},\ldots,\varepsilon_d^{6i})$,
which are positive definite and diagonal.
For $1\le i<k$ and $1\le r\le d$,
$(\Sigma_i-\Sigma_{i+1})_{rr}=\varepsilon_r^{6i}(1-\varepsilon_r^6)>0$.
Thus $\Sigma_1\succ\Sigma_2\succ\cdots\succ\Sigma_k$ when $k\ge2$.

For $1\le i\le k$ and $x\in\R^d$, let
\[
 p_i(x)=\frac{G_i(x)}{\int_{\R^d}G_i(y)\dd y},\qquad
 w_i=\frac{\int_{\R^d}G_i(y)\dd y}{\sum\limits_{a=1}^k\int_{\R^d}G_a(y)\dd y}.
\]
Each $p_i$ is a Gaussian density with covariance $\Sigma_i$, and the
weights satisfy $w_i>0$ and $\sum\limits_{i=1}^k w_i=1$. Hence
\[
 p(x)=\sum\limits_{i=1}^k w_i p_i(x)
 =\frac{\sum\limits_{i=1}^k G_i(x)}{\sum\limits_{i=1}^k\int_{\R^d}G_i(y)\dd y}
\]
is a $k$-component Gaussian mixture with diagonal covariance matrices.
The denominator is a positive constant, so $p$ has the same
nondegenerate modes as $\sum\limits_{i=1}^k G_i(x)$. This proves
Theorem~\ref{thm:construction}.
\end{proof}

\begin{samepage}
\section{Upper bound}\label{sec:upper}

Fix $k\ge2$. Let $f(x)=\sum\limits_{i=1}^k w_i f_i(x)$ be any
$k$-component Gaussian mixture on $\R^d$ as in Section~\ref{sec:introduction}.
For $1\le i\le k$, the component density $f_i$ has mean $\mu_i$
and positive definite covariance matrix $\Sigma_i$.
\subsection{Critical point equations}\label{sec:critical-equations}

For $1\le i\le k$, differentiation gives
$\nabla f_i(x)=f_i(x)\Sigma_i^{-1}(\mu_i-x)$.
For $1\le i\le k-1$, let $t_i=w_if_i(x)/(w_kf_k(x))$, and let
$t=(t_1,\ldots,t_{k-1})^\top$. The first-order condition $\nabla f(x)=0$ becomes
\end{samepage}
\begin{equation}\label{eq:first-order-ratios}
 0=\frac{\nabla f(x)}{w_kf_k(x)}
 =\sum\limits_{a=1}^k\frac{w_af_a(x)}{w_kf_k(x)}\Sigma_a^{-1}(\mu_a-x)
 =\Sigma_k^{-1}(\mu_k-x)+\sum\limits_{a=1}^{k-1}t_a\Sigma_a^{-1}(\mu_a-x).
\end{equation}
Let $A(t)=\Sigma_k^{-1}+\sum\limits_{a=1}^{k-1}t_a\Sigma_a^{-1}$.
The first-order condition \eqref{eq:first-order-ratios} becomes
\begin{equation}\label{eq:critical-point-solution}
 x=A(t)^{-1}\Big(\Sigma_k^{-1}\mu_k+\sum\limits_{a=1}^{k-1}t_a\Sigma_a^{-1}\mu_a\Big).
\end{equation}
For fixed $t$, $x$ is uniquely determined by \eqref{eq:critical-point-solution}. We now let
$t_1,\ldots,t_{k-1}$ vary independently over $(0,\infty)$ and denote
the solution by $x(t)$.
For $1\le i\le k-1$, we impose the original ratio identities at $x(t)$:
\begin{equation}\label{eq:component-ratios}
 t_i=\frac{w_if_i(x(t))}{w_kf_k(x(t))}.
\end{equation}
For $1\le i\le k-1$, let
\begin{equation}\label{eq:posterior-F}
 F_i(t)=\log t_i-\log\frac{w_if_i(x(t))}{w_kf_k(x(t))}.
\end{equation}
Taking logarithms in \eqref{eq:component-ratios} gives
\begin{equation}\label{eq:reduced}
 F_1(t)=\cdots=F_{k-1}(t)=0.
\end{equation}

By \cite[Theorem~3.8]{Nguyen2026}, the map $t\mapsto x(t)$ is a
bijection between the positive roots of \eqref{eq:reduced} and the
critical points of $f$.
At a positive root of \eqref{eq:reduced}, for $1\le i,j\le k-1$,
the chain rule and \eqref{eq:component-ratios} give
\begin{align*}
 \partial_jF_i(t)
 &=\frac{\partial_jt_i}{t_i}
   -\frac{w_kf_k(x(t))}{w_if_i(x(t))}
    \partial_j\Big(\frac{w_if_i(x(t))}{w_kf_k(x(t))}\Big)\\
 &=\frac{1}{t_i}\Big[\partial_jt_i
   -\partial_j\Big(\frac{w_if_i(x(t))}{w_kf_k(x(t))}\Big)\Big]\\
 &=\frac{1}{t_i}\partial_j\Big(t_i-\frac{w_if_i(x(t))}{w_kf_k(x(t))}\Big).
\end{align*}
The Jacobians differ only by nonzero row scalings.
Thus \cite[Proposition~3.9]{Nguyen2026} identifies the nondegenerate
positive roots of \eqref{eq:reduced} with the nondegenerate critical
points of $f$.

\subsection{Polynomial degrees}

We first write each $F_i$ as a sum of $\log t_i$ and a rational function.
By the definition of $A(t)$, its entries are affine, so $\det A(t)$
is a polynomial of degree at most $d$.
Let $\operatorname{adj}(A(t))$ be its adjugate matrix, and thus each entry
is a signed minor of size $d-1$ and has degree at most $d-1$.
For every $1\le i\le k$, multiplying \eqref{eq:critical-point-solution}
by $A(t)$ and using the definition of $A(t)$ gives
\[
 A(t)x(t)=\Sigma_k^{-1}\mu_k+\sum\limits_{a=1}^{k-1}t_a\Sigma_a^{-1}\mu_a,
 \qquad
 A(t)\mu_i=\Sigma_k^{-1}\mu_i+\sum\limits_{a=1}^{k-1}t_a\Sigma_a^{-1}\mu_i.
\]
Subtracting the second identity from the first gives
\[
 A(t)(x(t)-\mu_i)
 =\Sigma_k^{-1}(\mu_k-\mu_i)
  +\sum\limits_{a=1}^{k-1}t_a\Sigma_a^{-1}(\mu_a-\mu_i).
\]
Since $\operatorname{adj}(A(t))A(t)=[\det A(t)]I_d$,
left multiplication by $\operatorname{adj}(A(t))$ gives
\begin{equation}\label{eq:cramer-difference}
 [\det A(t)](x(t)-\mu_i)
 =\operatorname{adj}(A(t))
   \Big[\Sigma_k^{-1}(\mu_k-\mu_i)+\sum\limits_{a=1}^{k-1} t_a\Sigma_a^{-1}(\mu_a-\mu_i)\Big].
\end{equation}
Hence every coordinate of
$[\det A(t)](x(t)-\mu_i)$ is a polynomial of degree at most
$(d-1)+1=d$.
For every $x\in\R^d$ and $1\le i\le k-1$, the Gaussian density formula gives
\begin{equation}\label{eq:gaussian-log-ratio}
 -\log\Bigg(\frac{w_if_i(x)}{w_kf_k(x)}\Bigg)
 =\frac{1}{2}\Big[(x-\mu_i)^\top \Sigma_i^{-1}(x-\mu_i)
              -(x-\mu_k)^\top \Sigma_k^{-1}(x-\mu_k)\Big]
  -\log\Bigg(\frac{w_i\sqrt{\det\Sigma_k}}{w_k\sqrt{\det\Sigma_i}}\Bigg).
\end{equation}
For $1\le i\le k-1$, let
\[
 Q_i(t)=-[\det A(t)]^2\log\Bigg(\frac{w_if_i(x(t))}{w_kf_k(x(t))}\Bigg).
\]
By \eqref{eq:cramer-difference}, each quadratic term in
\eqref{eq:gaussian-log-ratio}, evaluated at $x=x(t)$ and multiplied by
$[\det A(t)]^2$, is a polynomial of degree at most $2d$.
The constant term in \eqref{eq:gaussian-log-ratio} becomes a constant
multiple of $[\det A(t)]^2$, also of degree at most $2d$.
Thus $Q_i$ is a polynomial of degree at most $2d$, and
\begin{equation}\label{eq:log-and-rational}
 F_i(t)=\log t_i+\frac{Q_i(t)}{[\det A(t)]^2}.
\end{equation}

For $1\le i,r\le k-1$, differentiating
\eqref{eq:log-and-rational} with respect to $t_r$ and multiplying by $t_i[\det A(t)]^3$ gives
\begin{equation}\label{eq:row-clearing}
 t_i[\det A(t)]^3\partial_rF_i
 =(t_i\partial_r\log t_i)[\det A(t)]^3
  +t_i\Big[\det A(t)\,\partial_rQ_i
                   -2Q_i\partial_r\det A(t)\Big].
\end{equation}
The factor $t_i\partial_r\log t_i$ is $1$ if $i=r$ and $0$ otherwise,
so the first term has degree at most $3d$.
Each term in the square brackets has degree at most $3d-1$,
so multiplication by $t_i$ gives degree at most $3d$.
Thus $t_i[\det A(t)]^3\partial_rF_i$ is a polynomial of degree
at most $3d$.
\subsection{Counting the roots}

We apply the Khovanskii--Rolle reduction in \cite[Theorems~2.1 and~2.3]{IY1995}
to the polynomial rows in \eqref{eq:row-clearing}.

\begin{lemma}\label{lem:counting-level-sets}
Let $k\ge2$, let $B\subseteq\R^{k-1}$ be an open box, and let
$F_1,\ldots,F_{k-1}:B\to\R$ be smooth. Let $\eta_1,\ldots,\eta_{k-1}\in\R$.
For $1\le j\le k-1$, let $\Gamma_j=\{t\in B:F_1(t)=\eta_1,\ldots,F_j(t)=\eta_j\}$
and assume that $\operatorname{rank}\Big(\mathrm D(F_1,\ldots,F_j)(t)\Big)=j$
for every $t\in\Gamma_j$.

\begin{samepage}
For $1\le i\le k-1$, let $R_i$ be a row of $k-1$ polynomials.
Assume that for each $i$ there is a function $\lambda_i:B\to(0,\infty)$
such that $R_i(t)=\lambda_i(t)\nabla F_i(t)^\top$ for every $t\in B$.
Let $\rho:B\to(0,\infty)$ be a polynomial such that
$\{t\in B:\rho(t)\ge c\}$ is compact for every $c>0$.
\par
\end{samepage}

For a polynomial map $P:B\to\R^{k-1}$, call $c\in\R^{k-1}$ regular
for $P$ if $\det\mathrm DP(t)\ne0$ whenever $t\in B$ and $P(t)=c$. Let
\[
 K(P)=\sup_{c\text{ regular for }P}\#\{t\in B:P(t)=c\}.
\]
For $0\le l\le k-1$ and $t\in B$, let
$P^{[l]}(t)=(P_1(t),\ldots,P_{k-1}(t))$, where, for each $1\le j\le k-1$,
\[
 P_j(t)=
 \begin{cases}
   \rho(t), & \text{if }j=l,\\[0.4em]
   \det\begin{pmatrix}
     \mathrm D(P_1,\ldots,P_{j-1})(t)\\
     R_1(t)\\
     \vdots\\
     R_{k-j}(t)
   \end{pmatrix}, & \text{if }j\ne l.
 \end{cases}
\]
Then the number of points in $\Gamma_{k-1}$ satisfies
\[
 \#\Gamma_{k-1}\le K(P^{[0]})+\frac12\sum\limits_{r=1}^{k-1}K(P^{[r]}).
\]
\end{lemma}

\begin{proof}
If $\Gamma_{k-1}$ is empty, the bound is immediate.
Assume $\Gamma_{k-1}$ is nonempty and let $\Gamma_0=B$.

\medskip
\noindent\emph{Separating level sets.}
For each $1\le j\le k-1$, we check that $\Gamma_j$ is a separating
solution of $R_j(t)\,\mathrm dt=0$ on $\Gamma_{j-1}$
\cite[Definition~2.1]{IY1995}. The rank assumption and the implicit
function theorem give smooth level sets with
$\dim\Gamma_j=k-1-j=\dim\Gamma_{j-1}-1$.

\cite[Definition~2.1]{IY1995} requires $\Gamma_{j-1}$ to be orientable.
For $j=1$, the open set $\Gamma_0=B$ has the usual orientation of $\R^{k-1}$.
For $j\ge2$, the rank condition gives linearly independent normal vectors
$\nabla F_1(s),\ldots,\nabla F_{j-1}(s)$ at each $s\in\Gamma_{j-1}$.
We call a tangent basis $v_1,\ldots,v_{k-j}$ at $s$ positive if
\[
 \det\Big[\nabla F_1(s)\ \cdots\ \nabla F_{j-1}(s)\ v_1\ \cdots\ v_{k-j}\Big]>0.
\]
The determinant is nonzero for every tangent basis, so its sign is
locally constant as the point and the basis vary continuously.
This gives an orientation of $\Gamma_{j-1}$.

We next check the three conditions in \cite[Definition~2.1]{IY1995}.
Fix $t\in\Gamma_j$.

\begin{enumerate}
\item[(1)] Let $v\in\R^{k-1}$. For $1\le i\le k-1$, the directional
derivative of the $i$th coordinate function at $t$ along $v$ is
$\mathrm dt_i(v)=\left.\frac{\mathrm d}{\mathrm ds}(t_i+sv_i)\right|_{s=0}=v_i$.
Thus $\mathrm dt(v)=v$, and
\[
 \bigl(R_j(t)\,\mathrm dt\bigr)(v)=R_j(t)v=\lambda_j(t)\nabla F_j(t)^\top v.
\]
A vector $v$ is tangent to $\Gamma_j$ exactly when
$\mathrm D(F_1,\ldots,F_j)(t)v=0$, or equivalently when
$\nabla F_i(t)^\top v=0$ for each $1\le i\le j$.
Taking $i=j$ gives $\bigl(R_j(t)\,\mathrm dt\bigr)(v)=0$
for every tangent vector.

\item[(2)] The matrix $\mathrm D(F_1,\ldots,F_j)(t)$ has $j$ rows and
rank $j$, so its image is $\R^j$. Thus there is a vector $v$ satisfying
\[
 \begin{cases}
  \nabla F_i(t)^\top v=0, & 1\le i<j,\\
  \nabla F_j(t)^\top v=1.
 \end{cases}
\]
The equations for $i<j$ make $v$ tangent to $\Gamma_{j-1}$.
The equation for $i=j$ gives $R_j(t)v=\lambda_j(t)>0$.

\item[(3)] Fix the vector $v$ from item~(2) and let
$U=\{u\in\Gamma_{j-1}:F_j(u)<\eta_j\}$.
Since $F_j$ is continuous, every boundary point $u$ of $U$ in $\Gamma_{j-1}$
satisfies $F_j(u)=\eta_j$ and hence lies in $\Gamma_j$.

Choose a smooth curve $u(s)$ in $\Gamma_{j-1}$ with $u(0)=t$ and $u'(0)=v$.
Since $F_j(u(0))=F_j(t)=\eta_j$, the chain rule gives
\begin{align}\label{eq:boundary-directional-derivative}
 \lim_{s\to0}\frac{F_j(u(s))-\eta_j}{s}
 &=\left.\frac{\mathrm d}{\mathrm ds}F_j(u(s))\right|_{s=0}
 =\nabla F_j(u(0))^\top u'(0)
 =\nabla F_j(t)^\top v=1.
\end{align}
Hence there is $\delta>0$ such that the quotient in
\eqref{eq:boundary-directional-derivative} is positive for $0<|s|<\delta$.
Thus $u(s)\in U$ for $-\delta<s<0$ and $u(s)\in\Gamma_{j-1}\setminus U$
for $0<s<\delta$. Since $u(s)\to t$, $t$ lies on the boundary of $U$ in
$\Gamma_{j-1}$.
Thus $\Gamma_j$ is the boundary of $U$ in $\Gamma_{j-1}$.

Let $w$ be any tangent vector to $\Gamma_{j-1}$ at $t$ pointing strictly
out of $U$. Choose a smooth curve $\gamma(s)$ in $\Gamma_{j-1}$
with $\gamma(0)=t$ and $\gamma'(0)=w$. For positive $s$ sufficiently close
to zero, $\gamma(s)$ lies outside $U$, so $F_j(\gamma(s))\ge\eta_j$.
Applying the chain rule as in \eqref{eq:boundary-directional-derivative}
gives
\[
 \nabla F_j(t)^\top w=\lim_{s\downarrow0}\frac{F_j(\gamma(s))-\eta_j}{s}\ge0.
\]
Since $w$ is tangent to $\Gamma_{j-1}$, we have
$\nabla F_i(t)^\top w=0$ for $1\le i<j$.
If $\nabla F_j(t)^\top w=0$, then all $j$ conditions in item~(1)
would hold, so $w$ would be tangent to $\Gamma_j$, contradicting the
assumption that $w$ points strictly out of $U$. Thus,
$\nabla F_j(t)^\top w>0$ and $R_j(t)w=\lambda_j(t)\nabla F_j(t)^\top w>0$.
\end{enumerate}
We have verified all three conditions in \cite[Definition~2.1]{IY1995},
so for each $1\le j\le k-1$, $\Gamma_j$ is a separating solution
of $R_j(t)\,\mathrm dt=0$ on $\Gamma_{j-1}$.
By \cite[Definition~2.2]{IY1995}, the chain
$B=\Gamma_0\supseteq\Gamma_1\supseteq\cdots\supseteq\Gamma_{k-1}$
gives $\Gamma_{k-1}$ as a separating solution on $B$ of the system
\begin{equation}\label{eq:rolle-differential-system}
 \begin{cases}
 R_1(t)\,\mathrm dt=0,\\
 \hphantom{R_1(t)\,\mathrm dt}\vdotswithin{=}\\
 R_{k-1}(t)\,\mathrm dt=0.
 \end{cases}
\end{equation}

\medskip
\noindent\emph{The initial count.}
The total number of equations in \cite[Definition~2.3]{IY1995}
is $\dim B=k-1$. The original system already has $k-1$ differential
equations, so the additional map is $B\to\R^0=\{0\}$.
The level set at $0$ is $B$, so $\Gamma_{k-1}\cap B=\Gamma_{k-1}\ne\varnothing$.
The derivative of the map restricted to the zero-dimensional
$\Gamma_{k-1}$ is the surjective linear map $\{0\}\to\{0\}$. Thus $0$
is a regular value of the map restricted to $\Gamma_{k-1}$. Hence
$(\Gamma_{k-1},B)$ is a regular solution of
\eqref{eq:rolle-differential-system}. By \cite[Definition~2.4]{IY1995},
the Khovanskii number of \eqref{eq:rolle-differential-system} is the least
upper bound on $\#(\Gamma\cap B)$ over all regular solutions $(\Gamma,B)$
of \eqref{eq:rolle-differential-system}. In particular, $\#\Gamma_{k-1}$
is at most the Khovanskii number of \eqref{eq:rolle-differential-system}.

\medskip
\noindent\emph{Reduction to polynomial systems.}
For $0\le j\le k-1$, $\Gamma_j$ is closed in $B$, so
$\{t\in\Gamma_j:\rho(t)\ge c\}$ is compact for every $c>0$.
Let $\{t_n\}$ be a sequence in $\Gamma_j$ that eventually lies outside
every compact subset of $\Gamma_j$. For every $c>0$, we then have
$\rho(t_n)<c$ for all sufficiently large $n$. Thus $\rho(t_n)\to0$,
so on each $\Gamma_j$, $\rho$ is a covering function as defined in
\cite[Definition~2.5]{IY1995}.

For $k=2$,
\eqref{eq:rolle-differential-system} becomes $R_1(t)\,\mathrm dt=0$.
The upper bound in \cite[Theorem~2.1]{IY1995} uses two polynomials.
By \cite[Definition~2.6]{IY1995}, one is the coefficient of $\mathrm dt_1$
in $R_1(t)\,\mathrm dt$, namely $(R_1)_1(t)$, where $(R_1)_1$ denotes
the first component of $R_1$. The other is the covering function $\rho$.
In the definition of $P^{[l]}$ in Lemma~\ref{lem:counting-level-sets},
take $j=1$. Then $l=0$ gives $P^{[0]}(t)=\det R_1(t)=(R_1)_1(t)$ and $l=1$ gives
$P^{[1]}(t)=\rho(t)$. Thus the two polynomials in the upper bound of
\cite[Theorem~2.1]{IY1995} agree with $P^{[0]}$ and $P^{[1]}$
in Lemma~\ref{lem:counting-level-sets}.

For $k\ge3$, we show that the $k$ maps in the upper bound of
\cite[Theorem~2.3, Equation~(2.14)]{IY1995} are precisely
$P^{[0]},\ldots,P^{[k-1]}$ in Lemma~\ref{lem:counting-level-sets}.
The construction in \cite[Equations~(2.11)--(2.13)]{IY1995}
replaces the $k-1$ differential equations in \eqref{eq:rolle-differential-system}
one at a time, starting with $R_{k-1}(t)\,\mathrm dt=0$.

For $1\le j\le k-1$, step $j$ begins with polynomials
$P_1,\ldots,P_{j-1}$ and differential equations
$R_1(t)\,\mathrm dt=0,\ldots,R_{k-j}(t)\,\mathrm dt=0$.
At step $j$, we replace $R_{k-j}(t)\,\mathrm dt=0$ by a polynomial
equation with left-hand side $P_j(t)$. By \cite[Equation~(2.11)]{IY1995}, $P_j(t)$ is
either $\rho(t)$ or the determinant from \cite[Equation~(2.9)]{IY1995}, which is
\[
 \det\begin{pmatrix}
  \mathrm DP_1(t)\\
  \vdots\\
  \mathrm DP_{j-1}(t)\\
  R_1(t)\\
  \vdots\\
  R_{k-j}(t)
 \end{pmatrix}.
\]
In \cite[Equation~(2.12)]{IY1995}, every step uses the determinant.
This gives $P^{[0]}$, since $j\ne0$ for every step $j$.
For $1\le l\le k-1$, \cite[Equation~(2.13)]{IY1995} uses $\rho$
at step $l$ and the determinant at every other step.
In particular, for $j>l$, row $l$ of the determinant is
$\mathrm DP_l(t)=\mathrm D\rho(t)$.
This is exactly the recurrence defining $P^{[l]}$ in
Lemma~\ref{lem:counting-level-sets}.

By \cite[Remark~2 after Definition~2.4]{IY1995}, the Khovanskii number
of the polynomial system with map $P^{[l]}$ is $K(P^{[l]})$, the
supremum of $\#\{t\in B:P^{[l]}(t)=c\}$ over regular values $c$.
By \cite[Theorem~2.1, Equation~(2.6)]{IY1995} for $k=2$ and
\cite[Theorem~2.3, Equation~(2.14)]{IY1995} for $k\ge3$, the Khovanskii number of
\eqref{eq:rolle-differential-system} is upper bounded by
\[
 K(P^{[0]})+\frac12\sum\limits_{l=1}^{k-1}K(P^{[l]}).
\]
By \cite[Definition~2.4]{IY1995}, the count $\#\Gamma_{k-1}$ for the
regular solution $(\Gamma_{k-1},B)$ is at most the Khovanskii number
of \eqref{eq:rolle-differential-system}. This proves the lemma.
\end{proof}

\begin{proposition}\label{prop:rolle-count}
For all integers $d\ge1$ and $k\ge2$, the number of nondegenerate
positive roots of \eqref{eq:reduced} is $O_k(d^{k-1})$, uniformly
over the weights, means and covariance matrices of the mixture.
\end{proposition}

\begin{proof}
Suppose that \eqref{eq:reduced} has at least $N$ distinct nondegenerate
positive roots, and choose $N$ of them. For $1\le i\le k-1$, choose $0<a_i<b_i$
so that these $N$ roots lie in the open box
$B=\prod\limits_{i=1}^{k-1}(a_i,b_i)$. Keep $B$ fixed, and let
\begin{equation}\label{eq:box-cover}
 \rho(t)=\prod\limits_{i=1}^{k-1}(t_i-a_i)(b_i-t_i).
\end{equation}
The polynomial $\rho$ has degree $2(k-1)$, is positive on $B$,
and tends to zero at the boundary of $B$.
For every $c>0$, the set $\{t\in B:\rho(t)\ge c\}$ is
compact.

\medskip
\noindent\emph{Regular level sets.}
Let $\eta_1,\ldots,\eta_{k-1}\in\R$, and consider the following
system for $t\in B$:
\begin{equation}\label{eq:perturbed-reduced}
 \begin{cases}
 F_1(t)=\eta_1,\\
 \hphantom{F_1(t)}\vdotswithin{=}\\
 F_{k-1}(t)=\eta_{k-1}.
 \end{cases}
\end{equation}
Choose $N$ pairwise disjoint open balls in $B$, each centered at
one of the $N$ chosen roots of \eqref{eq:reduced}.
By the inverse function theorem \cite[Theorem~4.5]{Lee2013},
we can choose the balls so that for every $(\eta_1,\ldots,\eta_{k-1})$
sufficiently close to zero, each ball contains exactly one nondegenerate
solution of \eqref{eq:perturbed-reduced}.
We also need the rank condition in Lemma~\ref{lem:counting-level-sets}.

For each $1\le j\le k-1$, the map
$(F_1,\ldots,F_j):B\to\R^j$ is $C^\infty$. Let
\[
 E_j=\Big\{(F_1(t),\ldots,F_j(t)):t\in B,\
       \operatorname{rank}\Big(\mathrm D(F_1,\ldots,F_j)(t)\Big)<j\Big\}.
\]
By Sard's theorem \cite[Theorems~4.1 and~7.2]{Sard1942},
$E_j$ has measure zero in $\R^j$, so the finite union
$\bigcup_{j=1}^{k-1}(E_j\times\R^{k-1-j})$ has measure zero in $\R^{k-1}$.
We can therefore choose $(\eta_1,\ldots,\eta_{k-1})$ sufficiently
close to zero so that $(\eta_1,\ldots,\eta_j)\notin E_j$
for every $1\le j\le k-1$.
If $t\in B$ satisfies the first $j$ equations of \eqref{eq:perturbed-reduced}, then
\begin{equation}\label{eq:regular-prefixes}
 \operatorname{rank}\Big(\mathrm D(F_1,\ldots,F_j)(t)\Big)=j.
\end{equation}

\medskip
\noindent\emph{Applying Lemma~\ref{lem:counting-level-sets}.}
For $1\le j\le k-1$, let $\Gamma_j=\{t\in B:F_i(t)=\eta_i
\text{ for }1\le i\le j\}$. The rank condition follows from
\eqref{eq:regular-prefixes}. The set $\Gamma_{k-1}$ contains one solution
of \eqref{eq:perturbed-reduced} in each of the $N$ disjoint balls
and may contain others outside the balls. Thus $N\le\#\Gamma_{k-1}$.
For $1\le i\le k-1$, let
\begin{equation}\label{eq:polynomial-row}
 R_i(t)=t_i[\det A(t)]^3(\partial_1F_i(t),\ldots,\partial_{k-1}F_i(t)).
\end{equation}
By \eqref{eq:row-clearing}, the entries of $R_i$ are polynomials of degree
at most $3d$. Let $\lambda_i(t)=t_i[\det A(t)]^3$. Then
$R_i(t)=\lambda_i(t)\nabla F_i(t)^\top$, and $\lambda_i(t)>0$ on $B$
since $t_i>0$ and $A(t)$ is positive definite.

For $0\le l\le k-1$, let $P^{[l]}=(P_1,\ldots,P_{k-1})$ be the
polynomial map defined in Lemma~\ref{lem:counting-level-sets}.
Lemma~\ref{lem:counting-level-sets} gives the second inequality in
\[
 N\le\#\Gamma_{k-1}\le K(P^{[0]})+\frac12\sum\limits_{l=1}^{k-1}K(P^{[l]}).
\]

\medskip
\noindent\emph{Degrees and root counts.}
To bound $K(P^{[l]})$, fix an integer $l$ with $0\le l\le k-1$.
If any component of $P^{[l]}$ is
constant, its Jacobian row is zero. Every regular value then
has an empty level set, so $K(P^{[l]})=0$.
Suppose that all components are nonconstant. If step $j$ uses
the determinant, $k-j$ rows have entries of degree at most $3d$
by \eqref{eq:row-clearing}, and the other rows are the gradients of $P_1,\ldots,P_{j-1}$.
Each term of the determinant uses one entry from each row, so
\begin{equation}\label{eq:degree}
 \deg P_j\le3(k-j)d+\sum\limits_{i=1}^{j-1}(\deg P_i-1).
\end{equation}
If step $j$ uses $\rho$, then $\deg P_j=\deg\rho=2(k-1)\le3(k-1)d$ by \eqref{eq:box-cover}.
Thus, in either case,
\begin{equation}\label{eq:generated-degree}
 \deg P_j\le3(k-1)d+\sum\limits_{i=1}^{j-1}\deg P_i
 \le3(k-1)d\,2^{j-1}.
\end{equation}
The last inequality follows by induction using
$\sum\limits_{i=1}^{j-1}2^{i-1}=2^{j-1}-1$.

Let $c=(c_1,\ldots,c_{k-1})\in\R^{k-1}$ be regular for $P^{[l]}$.
For $1\le i\le k-1$, the $i$th equation in the system $P^{[l]}(t)=c$
is $P_i(t)-c_i=0$. Since $P_i$ is nonconstant, $\deg(P_i-c_i)=\deg P_i$.
At every solution $t\in B$, we have
$\det\mathrm D(P^{[l]}-c)(t)=\det\mathrm DP^{[l]}(t)\ne0$,
so $t$ is a nonsingular solution over $\mathbb C$.
Applying B\'ezout's bound \cite[Theorem~4.106]{BPR2006} for each regular
value $c$ and taking the supremum gives, for each $l$ with $0\le l\le k-1$,
\begin{align}
 K(P^{[l]})&=\sup_{c\text{ regular for }P^{[l]}}\#\{t\in B:P^{[l]}(t)=c\}
 \le\prod\limits_{i=1}^{k-1}\deg P_i.\label{eq:bezout-product}
\end{align}
Combining Lemma~\ref{lem:counting-level-sets} with the uniform degree bound \eqref{eq:generated-degree}
and B\'ezout's bound \eqref{eq:bezout-product} gives
\begin{align}
 N &\le K(P^{[0]})+\frac{1}{2}\sum_{l=1}^{k-1}K(P^{[l]}) \notag\\
   &\le \Big(1+\frac{k-1}{2}\Big)\prod_{i=1}^{k-1}\bigl[3(k-1)d\,2^{i-1}\bigr] \notag\\
   &= (k+1)\,2^{\frac{1}{2}(k-1)(k-2)-1}(3k-3)^{k-1}d^{k-1}.\label{eq:final-root-count}
\end{align}
The right-hand side of \eqref{eq:final-root-count} equals $C_k d^{k-1}$ for a constant $C_k$ depending only on $k$.
Since the finite set of nondegenerate positive roots was arbitrary, \eqref{eq:reduced} has at most $C_k d^{k-1}$ nondegenerate positive roots.
\end{proof}

\subsection{Proof of the main theorem}

\begin{proof}[Proof of Theorem~\ref{thm:main}]
Proposition~\ref{prop:rolle-count} bounds the number of nondegenerate positive
roots of \eqref{eq:reduced}. To apply this bound to a mixture that may have
degenerate modes, we show that an arbitrarily small change in the weights
can make all critical points nondegenerate without decreasing the number of modes.

Let $F(t)=(F_1(t),\ldots,F_{k-1}(t))^\top$, where each $F_i$ is defined
in \eqref{eq:posterior-F} using the original weights. Thus
\eqref{eq:reduced} is the system $F(t)=0$.
For $\eta=(\eta_1,\ldots,\eta_{k-1})^\top\in\R^{k-1}$, let
\[
 (\widetilde w_1,\ldots,\widetilde w_k)
 =\frac{\bigl(w_1\exp(\eta_1),\ldots,w_{k-1}\exp(\eta_{k-1}),w_k\bigr)}
        {w_k+\sum_{i=1}^{k-1}w_i\exp(\eta_i)}.
\]
These weights are positive and sum to one.
Let $f_\eta(x)=\sum_{i=1}^k\widetilde w_i f_i(x)$.

Let $\widetilde x^*$ be a critical point of $f_\eta$. For $1\le i\le k-1$, let
$\widetilde t_i=\widetilde w_i f_i(\widetilde x^*)/(\widetilde w_k f_k(\widetilde x^*))$, and let
$\widetilde t=(\widetilde t_1,\ldots,\widetilde t_{k-1})^\top$.
Since the formula in \eqref{eq:critical-point-solution} does not depend on
the weights, the first-order condition \eqref{eq:first-order-ratios} for
$f_\eta$ gives $\widetilde x^*=x(\widetilde t)$. For $1\le i\le k-1$,
\eqref{eq:component-ratios} for $f_\eta$ becomes
\[
 \widetilde t_i
 =\frac{\widetilde w_i f_i(x(\widetilde t))}{\widetilde w_k f_k(x(\widetilde t))}
 =\exp(\eta_i)\frac{w_i f_i(x(\widetilde t))}{w_k f_k(x(\widetilde t))}.
\]
Taking logarithms and using \eqref{eq:posterior-F} with the original weights gives
\[
 F_i(\widetilde t)=\log\widetilde t_i
 -\log\frac{w_i f_i(x(\widetilde t))}{w_k f_k(x(\widetilde t))}=\eta_i.
\]
By Section~\ref{sec:critical-equations} applied to $f_\eta$, the map
$\widetilde t\mapsto x(\widetilde t)$ is a bijection from the positive
roots of $F(\widetilde t)=\eta$ to the critical points
of $f_\eta$, and this bijection preserves nondegeneracy.

We next show that $f_\eta$ has at least as many modes as $f$ when $\eta$
is sufficiently close to the origin. Let $x^*$ be a mode of $f$.
Since $f$ has finitely many critical points \cite[Theorem~1]{Okuno2026},
we can choose an open neighborhood of $x^*$ in which $f(x)\le f(x^*)$
and $x^*$ is the only critical point. Thus $x^*$ is a strict local maximum.

Choose pairwise disjoint closed balls $B^*$ centered at the modes $x^*$,
with $f(x^*)\!>\!\max_{x\in\partial B^*}f(x)$. For every $1\le i\le k$, the
weight $\widetilde w_i$ is a continuous function of $\eta$ and equals $w_i$
at $\eta=0$. Since
\[
 \max_{x\in B^*}|f_\eta(x)-f(x)|
 =\max_{x\in B^*}\left|\sum_{i=1}^k(\widetilde w_i-w_i)f_i(x)\right|
 \le\sum_{i=1}^k|\widetilde w_i-w_i|\max_{x\in B^*}f_i(x),
\]
$f_\eta$ converges uniformly to $f$ on each $B^*$ as $\eta\to0$.

\begin{samepage}
For the chosen mode $x^*$, uniform convergence on $B^*$ gives
$f_\eta(x^*)>\max_{x\in\partial B^*} f_\eta(x)$ whenever $\eta$ is sufficiently
close to the origin. The maximum of $f_\eta$ on $B^*$ is then attained in
its interior and is therefore a mode of $f_\eta$. Since $x^*$ was arbitrary
and $f$ has finitely many modes, we can take $\eta$ close enough to the
origin for this argument to apply to all the balls at once. The balls are
pairwise disjoint, so the resulting modes of $f_\eta$ are distinct.
\par\end{samepage}

By Sard's theorem \cite[Theorems~4.1 and~7.2]{Sard1942}, we may choose
a regular value $\eta$ of $F\colon(0,\infty)^{k-1}\to\R^{k-1}$ close
enough to the origin that each ball contains a mode of $f_\eta$.
Since $\eta$ is a regular value of $F$, every positive root of
$F(\widetilde t)=\eta$ is nondegenerate. Thus Proposition~\ref{prop:rolle-count},
applied to $f_\eta$, bounds the total number of positive roots of this system.
Taking this bound together with the bijection in Section~\ref{sec:critical-equations},
we obtain
\[
\begin{aligned}
\#\{\text{modes of }f\}
&\le \#\{\text{modes of }f_\eta\}\\
&\le \#\{\text{critical points of }f_\eta\}\\
&= \#\{\widetilde t\in(0,\infty)^{k-1}:F(\widetilde t)=\eta\}\\
&\le C_k d^{k-1},
\end{aligned}
\]
where $C_k$ depends only on $k$.

For the lower bound, fix $k$ and let $d\to\infty$. By Theorem~\ref{thm:construction},
\[
 m(d,k)\ge\binom{d+k-1}{k-1}
 =\frac{d^{k-1}}{(k-1)!}\prod_{j=1}^{k-1}\left(1+\frac{j}{d}\right)
 \sim\frac{d^{k-1}}{(k-1)!}.
\]
Combining the bounds proves $m(d,k)=\Theta_k(d^{k-1})$.
\end{proof}

\end{document}